\documentclass[11pt]{amsart}

\usepackage{amssymb,amsmath,amsfonts,amsthm,amscd,amsxtra,amstext}
\usepackage{mathrsfs,mathtools,nccmath,enumerate}
\usepackage{graphicx,color,colortbl,xcolor}
\usepackage{hyperref}
\hypersetup{hidelinks}
\usepackage{comment}
\usepackage{latexsym}

\renewcommand{\a}{\alpha}

\renewcommand{\d}{\delta}

\newcommand{\e}{\varepsilon}

\newcommand{\et}{\eta}

\renewcommand{\l}{\lambda}

\newcommand{\m}{\mu}
\newcommand{\n}{\nu}
\newcommand{\x}{\xi}

\newcommand{\s}{\sigma}
\renewcommand{\t}{\tau}

\newcommand{\NN}{{\mathbb N}}

\newcommand{\RR}{{\mathbb R}}

\newcommand{\Ccal}{\mathcal{C}}
\newcommand{\Dcal}{\mathcal{D}}

\newcommand{\Ocal}{\mathcal{O}}

\newcommand{\Xcal}{\mathcal{X}}

\newcommand{\fbar}{\bar{f}}

\renewcommand{\hbar}{\bar{h}}

\newcommand{\wbar}{\bar{w}}

\newcommand{\util}{\tilde{u}}
\newcommand{\vtil}{\tilde{v}}

\newcommand{\abs}[1]{\left|#1\right|}

\newcommand{\norm}[1]{\left\|#1\right\|}

\newcommand{\bpf}[1]{\noindent\textbf{Proof of \eqref{#1}:}}

\newcommand{\rd}{\partial}

\definecolor{black}{rgb}{0.0, 0.0, 0.0}
\definecolor{red}{rgb}{1.0, 0.5, 0.5}

\newcommand{\uubar}{\underline{u}}

\title[$L^2$-Asymptotic Stability of Oscillatory Shocks]{$L^2$-Asymptotic Stability of Oscillatory Shocks\\for KdV--Burgers Equation under Large Perturbations}
\author[Chen]{Geng Chen}
\address[Geng Chen]
{ Department of Mathematics, \newline
University of Kansas \\
Lawrence KS 66045, USA}
\email{gengchen@ku.edu}

\author[Eun]{Namhyun Eun}
\address[Namhyun Eun]
{ School of Mathematics, \newline
Korea Institute for Advanced Study (KIAS) \\
Seoul 02455, Republic of Korea}
\email{namhyuneun@kias.re.kr}

\author[Shen]{Yannan Shen}
\address[Yannan Shen]
{ Department of Mathematics, \newline
University of Kansas \\
Lawrence KS 66045, USA}
\email{yshen@ku.edu}
\newtheorem{theorem}{Theorem}[section]
\newtheorem{lemma}{Lemma}[section]

\newtheorem{proposition}{Proposition}[section]
\theoremstyle{remark}
\newtheorem{remark}{Remark}[section]

\theoremstyle{plain}

\numberwithin{equation}{section}

\begin{document}

\date{\today}

\subjclass{35B35, 35Q53, 35C07, 76L05}

\keywords{KdV--Burgers equation, Oscillatory shocks, Contraction, Time-asymptotic stability, Decay rates, Large perturbations}

\thanks{\textbf{Acknowledgment.}
G. Chen is partially supported by National Science Foundation (DMS-2306258, DMS-2605028).
N. Eun is partially supported by a KIAS Individual Grant (MG109001) at Korea Institute for Advanced Study and by a National Research Foundation of Korea (NRF) grant funded by the Korean government (MSIT) (No. RS-2026-25477288).
Y. Shen is partially supported by National Science Foundation (DMS-2206218).
N. Eun is deeply grateful to Professor Moon-Jin Kang for his constant encouragement.}

\begin{abstract}
We study the asymptotic stability of oscillatory shock profiles for the KdV--Burgers equation.
In a recent preprint (arXiv:2602.22652), Chen, Eun, Kang, and Shen proved the $L^2$-contraction of oscillatory shocks, up to a time-dependent shift, under arbitrarily large perturbations.
Their proof relies on a weighted Poincar\'e inequality.
This result holds when the dispersive parameter $\frac{\d(u_--u_+)}{2\e^2}$ lies in $(\frac{1}{4},\frac{1}{2})$, where $\d$ and $\e$ are the dispersion and viscosity coefficients, respectively, and $u_\pm$ are the far-field states of the shock.
The absence of any size restriction on the initial perturbation allowed them to obtain a uniform stability estimate and thereby justify the zero viscosity-dispersion limit.

In this paper, building on the framework developed in the aforementioned work, we simplify the proof of the \(L^2\)-contraction property and extend the range of the dispersive parameter to $(\frac{1}{4},\frac{5}{2})$.
Our proof relies on a new weighted Poincar\'e inequality whose weight reflects the behavior of the oscillatory shock profile on its rightmost decreasing interval.
We also derive both upper and lower bounds for the rightmost local maximum of the shock profile and use a new method to estimate the contribution of the entire oscillatory tail in a single step.
Furthermore, we establish asymptotic stability in $L^2$ and obtain an algebraic rate of convergence, which are missing from the preprint.
Our method also applies to monotone shock profiles.
\end{abstract}

\maketitle \centerline{\date}

\tableofcontents

\section{Introduction}
\setcounter{equation}{0}
We study the Cauchy problem for the Korteweg--de Vries--Burgers (KdVB) equation:
\begin{equation} \label{burgers}
u_t + \left(\frac{u^2}{2}\right)_x = \e u_{xx}-\d u_{xxx},
\qquad u(0,x)=u_0(x),
\end{equation}
where \(u=u(t,x)\) is the unknown for \(t>0\) and \(x\in\RR\).
The positive constants \(\e\) and \(\d\) denote dissipation (viscosity) and dispersion coefficients, respectively.
The KdVB equation provides a fundamental model for physical systems in which nonlinear transport, viscous dissipation, and dispersion interact.
For further background on the model, we refer the reader to the introduction of \cite{CEKS1} and the references therein.

\vspace{2mm}
We investigate the stability of viscous-dispersive shocks, which are traveling wave solutions of the KdVB equation.
The existence of such waves was established by Bona and Schonbek \cite{BS-PRSE85} in the 1980s.
These waves take the form \(u(t,x)=\util(x-\s t)\), where the profile satisfies
\begin{equation} \label{visS}
\begin{cases}
-\s \util' + \big(\frac{1}{2}\util^2\big)' =\e\util'' -\d\util''',\\
\lim_{\x\to\pm\infty} \util(\x) = u_\pm,\\
\lim_{\x\to\pm\infty} \util'(\x) = 0.
\end{cases}
\end{equation}
Here, \(u_-\) and \(u_+\) are the prescribed far-field states satisfying \(u_->u_+\).
The propagation speed \(\s\) is determined by the Rankine--Hugoniot condition for the Burgers flux:
\begin{equation}\label{sigma}
\s = \frac{\frac{1}{2}u_+^2 - \frac{1}{2}u_-^2}{u_+-u_-}
=\frac{u_-+u_+}{2}.
\end{equation}
It is also known from \cite{BS-PRSE85} that the qualitative behavior of the shock depends on the dispersive parameter \(\n \coloneqq \frac{\d(u_--u_+)}{2\e^2}\).
More precisely, the shock is monotone when \(\n \le \frac{1}{4}\), whereas it exhibits infinitely many oscillations when \(\n > \frac{1}{4}\).

\vspace{2mm}
The stability of viscous-dispersive shocks has been studied extensively, with early studies focusing on monotone shock profiles.
In 1985, Pego \cite{Pego-TAMS85} established the time-asymptotic stability of monotone profiles under small perturbations with zero mass by using the anti-derivative method \cite{Goodman-ARMA86,MN-85}.
The zero-mass condition was later removed in \cite{BRS-94} by allowing a constant shift of the shock profile.
Under an additional second-moment condition on the initial perturbation, an algebraic rate of convergence was obtained \cite{NS-91}.
We also refer to \cite{Engler-JDE02,Rajopadhye-95} for further perspectives on decay rates.
For general strictly convex fluxes, Pego and Weinstein \cite{PW-92} established the existence of traveling wave solutions and the spectral stability of monotone profiles.
Let us also mention \cite{EHK-26,HZ-ARMA00} for related stability results beyond the strictly convex case.

\vspace{2mm}
We turn to the stability of non-monotone shock waves.
The oscillatory nature of these profiles poses a major challenge in the stability analysis.
In \cite{Khodja-89}, Khodja employed the anti-derivative method to establish the asymptotic stability of oscillatory shock profiles under small perturbations.
However, this result is restricted to the mildly oscillatory regime, namely, when the dispersive parameter \(\n\) is sufficiently close to \(\frac{1}{4}\).
In a similar setting, an algebraic decay rate was obtained \cite{NS-92} under additional moment assumptions.
The stability of genuinely oscillatory shock profiles remained largely open for several decades.
Very recently, two distinct approaches have been developed to address this problem.
Barker, Bronski, Hur, and Yang \cite{BBHY-JDE25} investigated the spectral properties of the Schr\"odinger operator (associated with the last two terms on the right-hand side of \eqref{key1}) and derived a sufficient condition for the \(L^2\)-contraction of oscillatory shocks under arbitrarily large perturbations, up to a time-dependent shift (or a temporal modulation).
They verified this condition through a computer-assisted proof for \(\n\in[0.2533,3.9]\).
Their approach was subsequently extended to a two-dimensional model \cite{BCH-26}.
Under the spectral condition in \cite{BBHY-JDE25} and an additional first-moment condition, algebraic decay rates were also established \cite{SS-JNW25}.
On the other hand, Chen, Eun, Kang, and Shen \cite{CEKS1} established the \(L^2\)-contraction through a purely analytic approach, using a weighted Poincar\'e inequality.
This result covers the range \(\n\in(\frac{1}{4},\frac{1}{2})\) and was extended to two space dimensions in \cite{CRS-26}.
It is worth noting that both approaches for large perturbations in \cite{BBHY-JDE25,CEKS1} also apply to monotone shocks, with an analytical verification of the spectral condition in \cite{BBHY-JDE25} and a direct energy method in \cite{CEKS2}.
Finally, we point out that the time-asymptotic stability, which had indeed been observed numerically under large perturbations \cite{CG-77} long ago, was derived from the contraction property in \cite{BBHY-JDE25}.

\vspace{2mm}
In the present paper, we extend the range of the dispersive parameter \(\n\) for the \(L^2\)-contraction established in \cite{CEKS1} from \((\frac{1}{4},\frac{1}{2})\) to \((\frac{1}{4},\frac{5}{2})\).
We also establish time-asymptotic stability in \(L^2\), thereby extending the \(L^p\)-stability result of \cite{BBHY-JDE25} for \(2<p\le\infty\) to the endpoint \(p=2\).
Furthermore, by combining our contraction estimate with the ideas developed in \cite{SS-JNW25}, we obtain an algebraic rate of convergence.

\subsection{Main Results}
To formulate our main theorem,  we fix a smooth monotone reference profile \(\uubar\) that agrees with the prescribed far-field states outside the transition interval \((-1,1)\):
\begin{equation} \label{def:ubar}
\uubar(x) \coloneqq
\begin{cases}
u_-, &x\le-1,\\
u_+, &x\ge+1.
\end{cases}
\end{equation}
With this reference profile fixed, we introduce, for each \(T>0\), the regularity class
\[
\Xcal_T \coloneqq
\{u\colon\RR^+\times\RR\to\RR
\mid u-\uubar \in C([0,T];H^1(\RR)) \cap L^2(0,T;H^2(\RR))\}.
\]

We now state our main theorem.

\begin{theorem} \label{thm:main}
Let \(\e\), \(\d>0\), and let \(u_-\), \(u_+\in\RR\) satisfy \(u_->u_+\) and
\begin{equation}\label{cond1}
\frac{1}{4} < \frac{\d(u_--u_+)}{2\e^2} < \frac{5}{2}.
\end{equation}
Let \(\util\) be the corresponding non-monotone viscous-dispersive shock profile of \eqref{burgers}, connecting \(u_-\) to \(u_+\), with propagation speed \(\s\) given by \eqref{sigma}.
Assume that \(u_0-\util\in H^1(\RR)\), and let \(u\) be a global solution of \eqref{burgers} with initial data \(u_0\), satisfying \(u\in\Xcal_T\) for every \(T>0\).
Fix \(M>\frac{1}{2}\).
Then there exists a Lipschitz continuous shift \(X\colon[0,\infty)\to\RR\) with \(X(0)=0\), satisfying
\begin{equation} \label{X-def}
\dot{X}(t)
= -\frac{M}{(u_--u_+)}
\int_\RR \big(u(t,x+X(t))-\util(x-\s t)\big) \util'(x-\s t)dx,
\end{equation}
such that the following holds: for every \(t\ge 0\),
\begin{equation} \label{L2-stable}
\begin{aligned}
&\int_\RR \big(u(t,x)-\util(x-\s t-X(t))\big)^2 dx
+2(u_--u_+)\frac{(M-\frac{1}{2})}{M^2} \int_0^t |\dot{X}(\t)|^2 d\t \\
&\qquad +\frac{2\e}{101}\int_0^t \int_\RR \big((u(\t,x)-\util(x-\s \t-X(\t)))_x\big)^2 dx d\t
\le \int_\RR \big(u_0(x)-\util(x)\big)^2 dx.
\end{aligned}
\end{equation}
Moreover, for every \(p\in[2,\infty]\),
\begin{equation} \label{timeasy}
\lim_{t\to\infty} \norm{u(t,\cdot)-\util(\cdot-\s t-X(t))}_{L^p(\RR)}=0,
\end{equation}
and
\begin{equation} \label{shiftasy}
\lim_{t\to\infty} |\dot{X}(t)| =0.
\end{equation}
\end{theorem}

The original idea of our proof on the \(L^2\)-contraction comes from a recent work \cite{CEKS1} (see also \cite{CEKS2}) of the authors and Kang for the case when \(\frac{1}{4}<\n<\frac{1}{2}\).
In this paper, based on the framework of \cite{CEKS1}, we extend the \(L^2\)-contraction to the case when \(\frac{1}{4}<\n<\frac{5}{2}\).
The upper bound \(\frac{5}{2}\) on the dispersive parameter \(\n\) is not optimal within our framework.
However, further improvement of this bound would require a considerably more involved analysis.
Since one of the main objectives of this paper is to provide a direct and accessible proof of the \(L^2\)-contraction property, we do not pursue such a refinement here.
Moreover, our analysis relies on the structural properties of the oscillatory profile, whose explicit formula is not known.
This inherently causes some losses in our estimates, and so we do not expect the present approach to capture the optimal range of the parameter \(\n\).
The numerical observations in \cite{BBHY-JDE25} suggest a possible failure of \(L^2\)-contraction beyond the threshold \(\n \approx 4.096\).

\vspace{2mm}
The present proof constitutes a technical refinement of the argument in the earlier work \cite{CEKS1} in the following sense.
In \cite{CEKS1}, the contribution of the oscillatory tail was estimated inductively over successive intervals of monotonicity of the shock profile, showing \(L^2\)-contraction for \(M\ge \frac{8}{3}\).
Here, our new proof estimates the contribution of the oscillatory tail all at once, which avoids the losses incurred in passing from one interval of monotonicity to the next.
In particular, this yields \(L^2\)-contraction \eqref{L2-stable} for any \(M>\frac{1}{2}\), and it extends to the optimal case \(M=\frac{1}{2}\).
To see that \(M=\frac{1}{2}\) is sharp, we consider an initial perturbation equal to a constant \(c\neq0\) on \([-R,R]\) and smoothly cut off on the scale \(R\).
At the initial time \(t=0\), when \(R\to \infty\), the dissipation term in \eqref{key1} tends to zero, while the others in \eqref{key1} approach \(-M(u_--u_+)c^2\) and \(\frac{(u_--u_+)}{2}c^2\).
Thus, the contraction requires \(M\ge\frac{1}{2}\).

\vspace{2mm}
Indeed, the choice \(M=\frac{1}{2}\) suffices to show both \(L^2\)-contraction and time-asymptotic stability in \(L^p\) for \(p>2\).
We take \(M>\frac{1}{2}\) to obtain the dissipation of a positive multiple of \(|\dot{X}|^2\) in \eqref{L2-stable}.
This additional dissipation plays a crucial role in obtaining time-asymptotic stability in \(L^2\), a result that was not addressed in \cite{BBHY-JDE25,CEKS1}.
Moreover, the same dissipation was used in \cite[Theorem 1.4]{CEKS1} to justify the zero viscosity-dispersion limit.
We emphasize that the argument therein carries over directly to the present setting, thereby obtaining the same zero viscosity-dispersion limit throughout the extended range \(\n\in(\frac{1}{4},\frac{5}{2})\).

\vspace{2mm}
Two remarks on our main theorem are in order.

\begin{remark}
The definition of the shift \eqref{X-def} follows the idea of \cite{KV-AIHPC17} for viscous Burgers shocks and of \cite{BBHY-JDE25} for KdV--Burgers shocks.
For the class of initial data considered here, the existence of a global solution \(u\) satisfying \(u\in\Xcal_T\) for all \(T>0\) was established in \cite[Appendix A]{CEKS1}.
For any \(u \in \Xcal_T\), the right-hand side of \eqref{X-def} is Lipschitz in \(X\), uniformly in \(t\in[0,T]\).
Thus, the Cauchy--Lipschitz theorem guarantees the existence of a unique shift with \(X(0)=0\) on each finite time interval, and \eqref{L2-stable} yields a uniform bound on \(|\dot{X}|\) for all \(t\ge 0\).
\end{remark}

\begin{remark}
The reflection \(u(t,x)\mapsto -u(t,-x)\) changes the sign of \(\d\) and preserves the ordering of the far-field states.
Thus, Theorem \ref{thm:main} applies when \(\d<0\) as well, with \(-\d\) in place of \(\d\) in \eqref{cond1}.
We assume \(\d>0\) throughout.
In addition, the viscosity coefficient \(\e\) and the shock speed \(\s\) can be normalized simultaneously.
Indeed, setting \(v(t,x)\coloneqq u\big(\e t, \e(x+\s t)\big)-\s\) gives
\[
v_t + \left(\frac{v^2}{2}\right)_x
=v_{xx} -\frac{\d}{\e^2}v_{xxx}.
\]
The corresponding shock profile \(\vtil(\x)=\util(\e \x)-\s\) is stationary and connects \(s\) to \(-s\), where \(s\coloneqq \frac{u_--u_+}{2}\).
This normalization preserves the dimensionless parameter in \eqref{cond1} and the contraction property \eqref{L2-stable}, as explained in \cite[Section 5.1]{CEKS1}.
Thus, from Section \ref{sec:prelim} onward, we assume that \(\e=1\) and \(\s=0\).
\end{remark}

We now turn to the rate of convergence.
Under an additional assumption on initial perturbations, we obtain the following algebraic decay estimate.

\begin{theorem}\label{thm:rate}
Under the same assumptions as in Theorem \ref{thm:main}, suppose in addition that 
\begin{equation}\label{moment}
\int_\RR \abs{x} \abs{u_0(x)-\util(x)}^2 dx <\infty.
\end{equation}
Let \(X\) be the shift defined by \eqref{X-def}.
Then, for each \(2\le p<\infty\), the following holds:
\[
\norm{u(t,\cdot)-\util(\cdot-\s t-X(t))}_{L^p(\RR)}
= o(t^{-\frac{1}{p}}) \qquad \text{as } t\to\infty.
\]
Moreover, for any \(1<p<2\) and any \(\et>0\), there exists a constant \(C_{p,\et}>0\) such that 
\[
\norm{u(t,\cdot)-\util(\cdot-\s t-X(t))}_{L^p(\RR)}
\le C_{p,\et} t^{-\big(1-\frac{1}{p}\big)+\et}, \qquad \forall t\ge 1.
\]
In particular, \eqref{timeasy} also holds for \(1<p<2\).
\end{theorem}

The decay rate estimate based on the \(L^2\)-contraction was obtained in \cite[Theorem 1.2]{SS-JNW25}, where the spectral condition of \cite{BBHY-JDE25} and the first-moment condition \eqref{moment} were assumed.
This spectral assumption enters their proof only through the \(L^2\)-contraction and the associated dissipation in \eqref{L2-stable}.
Thus, once these estimates are available, their argument applies without further use of the spectral condition.
Moreover, for \(2\le p<\infty\), they showed an \(\Ocal(t^{-\frac{1}{p}})\) bound on the \(L^p\) norm of the perturbation.
With a slight modification, their argument also yields the corresponding little-\(o\) bound.
The details can be found in Section \ref{sec:rate}.
We also mention that decay rates can be found in \cite{HZ-ARMA00} as well, where the authors assumed spatial decay and smallness of the initial perturbation.

\vspace{2mm}
The previous works \cite{BBHY-JDE25,CEKS1} give \(L^p\) time-asymptotic stability for \(2<p\le\infty\).
The endpoint case \(p=2\) was addressed in \cite{SS-JNW25} under the additional first-moment condition \eqref{moment}, which still allows for large perturbations.
Our first main theorem, however, establishes asymptotic stability in \(L^2\) without any additional spatial localization assumption (see \eqref{timeasy}).
Regardless, the first-moment condition \eqref{moment} is still required in our analysis to derive decay rates and to establish time-asymptotic stability in \(L^p\) for \(1<p<2\).

\vspace{2mm}
Let us also discuss the decay rates for viscous Burgers shocks.
Kang and Vasseur \cite[Theorem 1.1]{KV-AIHPC17} obtained the convergence rate of the \(L^2\)-distance as \(\Ocal(t^{-\frac{1}{4}})\) for any initial perturbation in \(L^1(\RR)\cap L^2(\RR)\).
Their proof combines the \(L^2\)-contraction estimate of the form \eqref{L2-stable} with Kru\v{z}kov's \(L^1\)-contraction theory (see \cite{Kruzkov-69,Serre-04}), which does not extend to the KdVB equation with nonzero dispersion.
Since the \(L^2\)-contraction estimate of the form \eqref{L2-stable} is also available for viscous Burgers shocks, the argument in \cite{SS-JNW25} yields an \(L^2\)-decay rate of \(o(t^{-\frac{1}{2}})\) for any initial perturbation in \(L^2(\RR)\) satisfying \eqref{moment}.
These two decay rates correspond to different classes of initial perturbations, neither of which is contained in the other.

\vspace{2mm}
The rest of the paper is organized as follows.
Section \ref{sec:prelim} collects some preliminary facts about viscous-dispersive shock profiles.
In Section \ref{sec:poincare}, we establish a new weighted Poincar\'e inequality.
Upper and lower bounds for the rightmost local maximum of the oscillatory shock profile are derived in Section \ref{sec:shock}.
Finally, Section \ref{sec:pfofmain} is devoted to the proofs of our main theorems.

\section{Preliminaries}\label{sec:prelim}
\setcounter{equation}{0}
Throughout the remainder of the paper, following \cite{CEKS2,CEKS1}, we assume without loss of generality that \(\e=1\) and \(\s=0\).
In this setting, the shock is stationary, with far-field states given by 
\begin{equation} \label{stationary}
u_\pm = \lim_{\x\to\pm\infty} \util(\x) \eqqcolon \mp s.
\end{equation}
The corresponding viscous-dispersive shock profile satisfies 
\begin{equation} \label{t0}
\util' -\d\util'' = \frac{1}{2}(\util^2-s^2).
\end{equation}

\vspace{2mm}
We define an effective energy \(E\) by 
\begin{equation} \label{t1}
E(\x)\coloneqq
\frac{1}{6}(\util(\x)+s)^2(\util(\x)-2s)
+\frac{\d}{2}(\util'(\x))^2
\in \left(-\frac{2}{3}s^3,0\right).
\end{equation}
Then, \eqref{t0} yields 
\begin{equation} \label{t2}
E'(\x)=\util'(\x) \left(\frac{1}{2}(\util^2(\x)-s^2)+\d\util''(\x)\right)=(\util'(\x))^2 \ge 0,
\end{equation}
and hence \(E\) increases monotonically from \(E(-\infty)=-\frac{2}{3}s^3\) to \(E(+\infty)=0\).

\vspace{2mm}
We also mention the exponential decay of the shock profile at both far fields.
Let \(u_*\in\{s,-s\}\) and set \(z\coloneqq \util - u_*\).
It then follows from \eqref{t0} that 
\begin{equation}\label{z-eqn}
\d z'' - z' + u_* z = -\frac{1}{2}z^2.
\end{equation}
Since \(\d s>\frac{1}{4}\), the eigenvalues of the linearized equation at \(u_*=s\) are 
\[
\frac{1 \pm i\sqrt{4\d s-1}}{2\d},
\]
whereas the negative eigenvalue at \(u_*=-s\) is \(\frac{1-\sqrt{4\d s+1}}{2\d}\).
Thus, standard theory for autonomous ODEs yields that 
\begin{align*}
\abs{\util(\x)-s} + \abs{\util'(\x)} &= \Ocal(e^{-\l_- \abs{\x}}), \qquad \text{as } \x\to -\infty,\\
\abs{\util(\x)+s} + \abs{\util'(\x)} &= \Ocal(e^{-\l_+ \abs{\x}}), \qquad \text{as } \x\to +\infty,
\end{align*}
for any \(\l_-\) and \(\l_+\) satisfying 
\[
0<\l_-<\frac{1}{2\d}, \qquad
0<\l_+<\frac{\sqrt{4\d s+1}-1}{2\d}.
\]
Then, \eqref{z-eqn} gives the same decay rates for \(\util''\) at the corresponding far fields.
One important remark is that these decay estimates ensure that the boundary terms at the far fields vanish when we integrate by parts below.

\vspace{2mm}
The key assertion of Theorem \ref{thm:main} is the \(L^2\)-contraction property.
To be specific, we need to show that the \(L^2\)-distance is non-increasing in time.
To this end, we consider the time derivative of the squared \(L^2\)-distance between the shifted solution \(u^X\) and the viscous-dispersive shock profile \(\util\):
\[
\frac{d}{dt}\int_\RR (u^X-\tilde u)^2 d\x
=\frac{d}{dt}\int_\RR (u-\tilde u^{-X})^2 d\x,
\]
where \(u^X(t,x) \coloneqq u(t,x+X(t))\) and \(\util^{-X}(t,x) \coloneqq \util(x-X(t))\).
The following lemma provides an identity for this time derivative.
This identity forms the basis of our \(L^2\)-contraction analysis.

\begin{lemma} \label{lem:RHS}
Let \(\util\) be the viscous-dispersive shock profile satisfying \eqref{visS} with \eqref{stationary}.
For any solution \(u\in\Xcal_T\) of \eqref{burgers} and any Lipschitz continuous function \(X\colon[0,T]\to\RR\), the following identity holds: for almost every \(t\in(0,T)\),
\begin{equation} \label{key1}
\frac{d}{dt} \left(\frac{1}{2}\int_\RR (u^X-\tilde u)^2 d\x\right)
=\dot{X}(t) \int_\RR (u^X-\util)\util'd\x
-\frac{1}{2}\int_\RR (u^X-\util)^2 \util' d\x
- \int_\RR ((u^X-\util)_\x)^2 d\x.
\end{equation}
\end{lemma}
\begin{proof}
The proof can be found in \cite[Appendix B]{CEKS1} (see also \cite{BBHY-JDE25,KV-AIHPC17}).
\end{proof}

\section{Weighted Poincar\'e Inequalities}\label{sec:poincare}
\setcounter{equation}{0}
The stability of viscous and viscous-dispersive shock profiles is a central problem in the analysis of nonlinear PDEs.
The recent development of the \(a\)-contraction method with shifts \cite{KV-AIHPC17,KV-JEMS21} has provided a robust tool for the study of shock stability.
A key ingredient of the \(a\)-contraction method is the following weighted Poincar\'e inequality \cite{KV-JEMS21}.

\begin{lemma}\label{lem:KV}
Let \(f\in L^2(0,1)\) satisfy \(\int_0^1 y(1-y)|f'(y)|^2 dy <\infty\).
Then, the following holds:
\begin{equation}\label{KV}
\int_0^1 \bigg|f(y)-\int_0^1 f(z) dz\bigg|^2 dy
\le \frac{1}{2} \int_0^1 y(1-y)|f'(y)|^2 dy.
\end{equation}
\end{lemma}

The key feature of this inequality is its weight \(y(1-y)\).
The underlying idea goes back to \cite{KV-AIHPC17}, where it was used to study the viscous Burgers equation, that is, the KdV--Burgers equation without dispersion.

To clarify the role of this weight, we discuss the viscous Burgers equation 
\[
u_t + \left(\frac{u^2}{2}\right)_x = u_{xx},
\]
which also admits viscous shocks as traveling wave solutions.
The squared \(L^2\)-norm of the perturbation satisfies the same evolution identity as in Lemma \ref{lem:RHS}, since the contribution of the dispersive term vanishes after integration by parts.
We define the shift \(X(t)\) through the ODE 
\[
\dot{X}(t) = -\frac{K}{u_--u_+}\int_\RR (u^X-\util)\util' d\x
= -\frac{K}{2s}\int_\RR (u^X-\util)\util' d\x,
\]
where \(K>0\) is a constant.
We then introduce the normalized variable
\begin{equation}\label{ztu}
y(\x) \coloneqq \frac{u_--\util(\x)}{u_--u_+}
=\frac{s-\util(\x)}{2s}, \qquad
dy = -\frac{\util'}{2s}d\x.
\end{equation}
This change of variables maps \(\RR\) onto \((0,1)\).
Using \eqref{t0} with \(\d=0\), namely,
\begin{equation}\label{t0-equal}
-\util' = \frac{1}{2}(s-\util)(\util+s),
\end{equation}
we rewrite the right-hand side of \eqref{key1} as
\begin{equation}\label{L2dis}
-2s K \left(\int_0^1 w dy\right)^2
+s\int_0^1 w^2 dy
-s\int_0^1 y(1-y)(w_y)^2 dy,
\end{equation}
where \(w(t,y(\x))\coloneqq u^X(t,\x)-\util(\x)\) is the perturbation.
Then, applying \eqref{KV}, we find that the expression in \eqref{L2dis} is non-positive whenever \(K\ge \frac{1}{2}\), and this yields the desired \(L^2\)-contraction.

\vspace{2mm}
The calculation above shows that, under the change of variables \eqref{ztu}, the profile identity \eqref{t0-equal} produces precisely the weight \(y(1-y)\) in the dissipation term.
This is exactly the quadratic weight appearing in the Poincar\'e inequality \eqref{KV}.

\vspace{2mm}
The same argument extends to monotone viscous-dispersive shocks of the KdVB equation \cite{CEKS2}.
Under the normalization \(\e=1\) and \(\s=0\), the quantitative profile estimates established there take the form 
\[
(\sqrt{2}-1)(s-\util)(\util+s)
\le -\util'
\le (s-\util)(\util+s).
\]
That is, the profile identity \eqref{t0-equal} is replaced by two-sided bounds.
Using the lower bound reduces the coefficient in the weighted derivative square term of \eqref{L2dis} from \(s\) to \(2s(\sqrt{2}-1)\).
Since this coefficient is still larger than \(\frac{s}{2}\), the variance term can be controlled by the dissipation with the aid of the weighted Poincar\'e inequality \eqref{KV}.
Thus, the \(L^2\)-contraction follows.

\vspace{2mm}
In fact, analogous profile estimates arise in many systems of PDEs of fluid dynamics.
For the shock profile \(\vtil\) of the specific volume variable, these estimates take the form 
\begin{equation}\label{jacobian}
\abs{\vtil' -C^*(v_--\vtil)(\vtil-v_+)}
\le C\abs{v_--v_+}\abs{\vtil'},
\end{equation}
with an error of order \(\abs{v_--v_+}\) for small-amplitude shocks.
After a change of variables similar to \eqref{ztu}, estimates of this type give a lower bound for the dissipation in terms of the squared derivative with the weight \(y(1-y)\).
This bound allows one to apply the weighted Poincar\'e inequality \eqref{KV} and the \(a\)-contraction method.
This approach has been used to study the stability of shocks and composite waves containing shocks in the barotropic Navier--Stokes equations \cite{KV-JEMS21,KVW-ADV23}, the Navier--Stokes--Fourier equations \cite{KVW-ARMA25}, the Navier--Stokes--Korteweg equations \cite{EKK-26,HK-SIMA26}, the radiative Euler equations \cite{CE-26}, and the Boltzmann equation \cite{CKK-26,WY-25}.
We also refer to \cite[Theorem 1.2, Corollary 1.1]{EE-CMS26} for a concrete illustration of how a profile estimate of the form \eqref{jacobian} enters the \(a\)-contraction method, and to \cite{EEK-JMPA27} for the corresponding application to shock stability.

\vspace{2mm}
In the earlier work \cite{CEKS1} on the stability of oscillatory shocks, we developed an inductive argument in which we applied the same weighted Poincar\'e inequality \eqref{KV} separately on each interval of monotonicity of the shock profile.
On the rightmost decreasing interval, this argument relies on the following lower bound for the shock derivative: 
\[
-\util'(\x) \gtrsim (u_0-\util(\x))(\util(\x)+s), \qquad \forall \x>\x_0,
\]
where \(\x_0\) is the location of the rightmost local extremum of \(\util\), at which the profile attains its global maximum \(u_0=\util(\x_0)\).
A sharper lower bound was also known in \cite{CEKS1}:
\[
-\util'(\x) \gtrsim (u_0-\util(\x))^{\frac{1}{2}}(\util(\x)+s), \qquad \forall \x>\x_0.
\]
We extend this latter bound later in the paper (see Lemma \ref{prop:RM}).
The first bound is substantially weaker than the second near \(\util=u_0\).
Consequently, applying \eqref{KV} with the first bound uses a larger amount of the available dissipation than necessary.
To reduce this loss, we consider the following Poincar\'e inequality, whose weight \(y\sqrt{1-y}\) reflects the behavior of the sharper lower bound near \(\util=u_0\).
This refinement allows us to raise the threshold for \(\n\) in our previous \(L^2\)-contraction result \cite{CEKS1} from \(\frac{1}{2}\) to \(\frac{5}{2}\).

\begin{lemma}\label{lem:poincare}
Let \(f\in L^2(0,1)\) satisfy \(\int_0^1 y\sqrt{1-y} |f'(y)|^2 dy<\infty\).
Then, the following holds:
\begin{equation}\label{poincare}
\int_0^1 \bigg|f(y) - \int_0^1 f(z)dz \bigg|^2 dy
\le \frac{5}{14}\int_0^1 y\sqrt{1-y} |f'(y)|^2 dy.
\end{equation}
\end{lemma}

The proof of Lemma \ref{lem:poincare} relies on the following ground-state identity.
\begin{lemma}\label{lem:gsi}
Let \(F\in H^1(0,1)\) satisfy \(F(0)=F(1)=0\), and let \(v\in \Ccal^2(0,1)\) be strictly positive on \((0,1)\).
Assume that \(\int_0^1 \big|\frac{v''}{v}\big| F^2 dy < \infty\).
Then, it holds that
\begin{equation}\label{gsi}
\int_0^1 |F'|^2 dy
+\int_0^1 \frac{v''}{v} F^2 dy
=\int_0^1 v^2 \bigg|\left(\frac{F}{v}\right)'\bigg|^2 dy \ge 0.
\end{equation}
\end{lemma}

\begin{proof}
The ground-state identity is classical; see, for example, \cite{Davies}.
We include a proof in the present mono-dimensional setting for the sake of completeness.

We first assume that \(F\) has compact support in \((0,1)\) and introduce the following function:
\[
Q(y) \coloneqq \frac{v'(y)}{v(y)},
\]
which satisfies 
\[
Q' + Q^2 = \frac{v''}{v}.
\]
Then, a direct calculation yields that for almost every \(y\in(0,1)\), 
\begin{align*}
v^2 \bigg|\left(\frac{F}{v}\right)'\bigg|^2
=\abs{F'-QF}^2
&=\abs{F'}^2 -2QFF' + Q^2 F^2\\
&=\abs{F'}^2 - (Q F^2)' + \frac{v''}{v}F^2.
\end{align*}
Integrating over \((0,1)\) gives \eqref{gsi}, since the boundary term vanishes.

Now let \(F\in H^1(0,1)\) satisfy \(F(0)=F(1)=0\), and choose a sequence of cutoff functions \(\chi_n \in \Ccal_c^\infty(0,1)\) such that \(0\le \chi_n\le1\) and \(\norm{\chi_n F - F} \to 0\) in \(H^1(0,1)\).
Using the ground-state identity with \(\chi_n F\) and passing to the limit as \(n\to\infty\), we obtain \eqref{gsi} for \(F\).
\end{proof}

We are now ready to prove Lemma \ref{lem:poincare}.

\begin{proof}[Proof of Lemma \ref{lem:poincare}]
We first note that \(f\in H_{loc}^1(0,1)\) and assume that \(f\) is bounded.\\
Let \(\fbar \coloneqq \int_0^1 f(z)dz\).
We introduce 
\[
F(y)\coloneqq \int_0^y \left(f(z)-\fbar\right) dz, \qquad
v(y)\coloneqq y(1-y)(5-2y).
\]
Then, \(F(0)=F(1)=0\) and \(F'=f-\fbar\).
The choice of \(v\) gives 
\begin{equation}\label{vppv}
-\frac{v''}{v} = \frac{14-12y}{y(1-y)(5-2y)}
\ge \frac{14}{5}\frac{1}{y\sqrt{1-y}}, \qquad \forall y\in(0,1),
\end{equation}
which can be verified by an elementary calculation as follows.
Setting \(q \coloneqq \sqrt{1-y}\), we can write the inequality in \eqref{vppv} as 
\[
\frac{12q^2+2}{3+2q^2} \ge \frac{14}{5}q,
\]
or, equivalently, 
\[
14q^3 - 30q^2 +21q -5
=(q-1)(14q^2-16q+5) \le 0.
\]
The last inequality follows from \(0<q<1\) and \(14q^2-16q+5>0\).

Since \(F'\) is bounded and \(F\) vanishes at both endpoints, it holds that \(\int_0^1 \big|\frac{v''}{v}\big|F^2 dy < \infty\).\\
Then, Lemma \ref{lem:gsi} yields that
\[
\int_0^1 \abs{F'}^2 dy + \int_0^1 \left(\frac{v''}{v}\right)F^2 dy \ge 0.
\]
This together with \eqref{vppv} implies that 
\begin{equation}\label{FFp}
\int_0^1 \frac{1}{y\sqrt{1-y}}F^2 dy
\le \frac{5}{14} \int_0^1 \abs{F'}^2 dy.
\end{equation}

Using \(F'=f-\fbar\) and integrating by parts, we obtain
\begin{align*}
\int_0^1 \abs{F'}^2 dy
=-\int_0^1 F f' dy
&\le \left(\int_0^1 \frac{1}{y\sqrt{1-y}}F^2 dy\right)^{\frac{1}{2}}
\left(\int_0^1 y\sqrt{1-y}\abs{f'}^2 dy\right)^{\frac{1}{2}}\\
&\le \left(\frac{5}{14} \int_0^1 \abs{F'}^2 dy\right)^{\frac{1}{2}}
\left(\int_0^1 y\sqrt{1-y}\abs{f'}^2 dy\right)^{\frac{1}{2}}.
\end{align*}
Here, the last step follows from \eqref{FFp}.
Notice that since \(f\) is bounded and \(F\) vanishes at both endpoints, the boundary term vanishes upon integration by parts.
If \(\norm{F'}_{L^2(0,1)}>0\), dividing by this norm and squaring gives \eqref{poincare}.
If \(F'=0\) almost everywhere, the conclusion is immediate.

Finally, for a general \(f\), using the estimate with the truncations \(f_N \coloneqq \max\{-N,\min\{f,N\}\}\) gives the desired conclusion.
Indeed, since \(f_N \to f\) in \(L^2(0,1)\) and \(|f_N'|\le |f'|\) almost everywhere, letting \(N\to\infty\) yields \eqref{poincare}.
This completes the proof.
\end{proof}

\section{Bounds on Rightmost Local Maximum}\label{sec:shock}
\setcounter{equation}{0}
In the earlier study \cite{CEKS1}, an upper bound was established for the rightmost local maximum of the oscillatory shock profile, which is also its global maximum.
The proof relies on an approximation of the shock derivative on its rightmost decreasing interval.
More precisely, this approximation, combined with the effective energy, yields the desired upper bound.
However, the analysis in \cite{CEKS1} was restricted to the regime \(\d s <1\).
As discussed in \cite[Remark 2.2]{CEKS1}, the upper bound obtained therein is already quite sharp, with a relatively small approximation error.
Our primary goal here is therefore to obtain the same upper bound throughout the entire oscillatory regime \(\d s>\frac{1}{4}\), rather than to sharpen it further.

To this end, we first show Lemma \ref{lem:RM}.
The proof follows the same contradiction argument as in \cite{CEKS1}, with a single modification in the second part of the proof.
In \cite{CEKS1}, the restriction \(\d s<1\) was imposed to ensure that \eqref{pos-con} holds.
Here, we establish \eqref{pos-con} through a separate contradiction argument, thereby removing this restriction.

\begin{lemma} \label{lem:RM}
Let \(A\) be a positive constant which satisfies \(\frac{1}{4}<A<\infty\).
Assume that \(\frac{1}{4}<\d s<A\).\\
Let \(k\) be a positive constant satisfying 
\begin{equation} \label{RM-ass}
0< k\le 1, \qquad
k < \frac{2\sqrt{A}}{1+\sqrt{1+4A}} \sqrt{\frac{s}{u_0-s}},
\end{equation}
and set \(\l\coloneqq\frac{k}{\sqrt{A}}\sqrt{\frac{u_0-s}{u_0+s}}\).
Then, for any \(\x \in (\x_0,\infty)\), the following holds:
\begin{equation} \label{RM-ineq} 
-\util'(\x) \ge \l \sqrt{s} (u_0-\util(\x))^\frac{1}{2}(\util(\x)+s).
\end{equation}
Define \(\a>0\) by \(u_0=(1+\a)s\).
Then, it satisfies
\begin{equation} \label{alpha}
\a < \left(\frac{2\sqrt{A}}{1+\sqrt{1+4A}}\right)^2,
\end{equation}
from which the following inequality follows:
\begin{equation}\label{pos-con}
\frac{2s}{1+\sqrt{1+4A}} - \frac{1}{\sqrt{A}}\sqrt{s}\sqrt{u_0-s} > 0.
\end{equation}
\end{lemma}

\begin{proof}
The proof of \eqref{RM-ineq} is identical to that of \cite[Lemma 3.1]{CEKS1}.
Thus we omit it and focus on the proof of \eqref{alpha}.
By the definition of the effective energy \(E\), we have 
\[
E(+\infty)-E(\x_0)
=\int_{\x_0}^\infty (\util')^2 d\x
=\frac{1}{6}(2s-u_0)(u_0+s)^2.
\]
On the other hand, the above approximation of the shock derivative, i.e., \eqref{RM-ineq} implies 
\begin{align*}
\frac{1}{6}(2s-u_0)(u_0+s)^2
=\int_{\x_0}^\infty (\util')^2 d\x
&\ge \l \sqrt{s} \int_{\x_0}^\infty (u_0-\util)^\frac{1}{2} (\util+s) (-\util')d\x\\
&= \l \sqrt{s} \int_{-s}^{u_0} (u_0-\util)^\frac{1}{2} (\util+s) d\util
=\frac{4}{15}\l\sqrt{s}(u_0+s)^\frac{5}{2}.
\end{align*}
Consequently, 
\[
2s-u_0
\ge \frac{8}{5}\l \sqrt{s} \sqrt{u_0+s}
=\frac{8}{5} \frac{k}{\sqrt{A}} \sqrt{s} \sqrt{u_0-s}.
\]
Since \(u_0 = (1+\a)s\) and \(\a\in(0,1)\), this can be rewritten as follows: 
\begin{equation}\label{1-alpha}
1-\a \ge \frac{8}{5} \frac{k}{\sqrt{A}} \sqrt{\a}.
\end{equation}
To proceed further, we fix the shock profile so that the corresponding \(\a\) remains fixed throughout the argument.
Then we assume, to the contrary, that 
\begin{equation}\label{cont-ass}
\a \ge \frac{4A}{\big(1+\sqrt{1+4A}\big)^2}.
\end{equation}
This immediately implies that 
\begin{equation}\label{cont-obs}
1-\a \le 
\frac{2}{1+\sqrt{1+4A}}.
\end{equation}
On the other hand, \eqref{cont-ass} implies that the upper bound on \(k\) in \eqref{RM-ass} is at most \(1\).
Thus, letting
\[
k \ \uparrow \ 
\frac{2\sqrt{A}}{1+\sqrt{1+4A}} \frac{1}{\sqrt{\a}},
\]
we deduce from \eqref{1-alpha} that 
\[
1-\a \ge \frac{16}{5\big(1+\sqrt{1+4A}\big)},
\]
which contradicts \eqref{cont-obs}.
Thus, \eqref{alpha} holds, and so does \eqref{pos-con}.
This completes the proof.
\end{proof}

The following lemmas provide upper and lower bounds for the rightmost local maximum \(u_0\) of the shock profile.
The key ingredient is a sharper approximation (than \eqref{RM-ineq}) of the shock derivative, which in turn yields an upper bound on \(u_0\).
Both the approximation and the upper bound coincide with those obtained in \cite{CEKS1}, but are now valid for a broader range of \(\d s\).
The lower bound for \(u_0\) is new and is likewise established by contradiction.

\vspace{2mm}
We first present the following lemma, which provides an upper bound for \(u_0\).

\begin{lemma} \label{prop:RM}
Let \(A\) be a positive constant which satisfies \(\frac{1}{4}<A<\infty\).
Assume that \(\frac{1}{4}<\d s<A\).\\
Let \(\l\) and \(\m\) be constants satisfying
\begin{equation} \label{mu-lda}
\l=\frac{1}{\sqrt{A}}\sqrt{\frac{u_0-s}{u_0+s}}, \qquad
\m=\frac{\frac{2s}{1+\sqrt{1+4A}}-\frac{1}{\sqrt{A}}\sqrt{s}\sqrt{u_0-s}}{u_0+s}.
\end{equation}
Then, the following holds:
\begin{equation} \label{RM-ineq_2} 
-\util'(\x) \ge
\l \sqrt{s} (u_0-\util(\x))^\frac{1}{2}(\util(\x)+s)
+\m (u_0-\util(\x))(\util(\x)+s), \quad \forall\, \x\in(\x_0,\infty).
\end{equation}
Furthermore, the rightmost local maximum \(u_0\) satisfies the following upper bound:
\begin{equation} \label{u0-upper}
u_0-u_- \le \frac{(u_--u_+)}{2} \frac{1}{100A} \Big(\sqrt{9+25(\sqrt{1+4A}-1)^2}-3\Big)^2,
\end{equation}
or equivalently, for \(\a>0\) such that \(u_0=(1+\a)s\), the following holds:
\begin{equation} \label{alpha-sharp}
\a \le \frac{1}{100A}\Big(\sqrt{9+25(\sqrt{1+4A}-1)^2}-3\Big)^2.
\end{equation}
\end{lemma}

\begin{proof}
In the derivation of the upper bound for \(u_0\) in \cite[Proposition 3.2 and Theorem 2.1]{CEKS1}, the restriction \(A\le 1\) was imposed only to ensure the positivity of \(\m\).
Since we have already established this positivity independently in \eqref{pos-con} throughout the oscillatory regime, the remainder of the argument carries over unchanged.
Therefore, we omit the details.
\end{proof}

The next lemma provides a lower bound for \(u_0\) in the regime \(\frac{15}{8}\le \d s<\frac{5}{2}\), which will be used later in the stability analysis.

\begin{lemma}\label{lem:lbu0}
Assume that \(\d s>\frac{1}{4}\), and let \(\a>0\) be defined by \(u_0=\util(\x_0)=(1+\a)s\).\\
Then the following holds:
\begin{enumerate}
\item[(i)] Let \(A\) be a constant satisfying \(0<A<\d s\), and let \(\l\) and \(\m\) be given by \eqref{mu-lda}.
If
\begin{equation}\label{mu-con}
\m \d (u_0 + s) \ge \frac{2}{3},
\end{equation}
then
\begin{equation} \label{RM-ineq_3} 
-\util'(\x) \le
\l \sqrt{s} (u_0-\util(\x))^\frac{1}{2}(\util(\x)+s)
+\m (u_0-\util(\x))(\util(\x)+s), \quad \forall\, \x\in(\x_0,\infty).
\end{equation}
Consequently, the rightmost local maximum \(u_0\) satisfies
\begin{equation}\label{u0-lower1}
u_0-u_- \ge \frac{(u_--u_+)}{2} \frac{1}{100A} \Big(\sqrt{9+25(\sqrt{1+4A}-1)^2}-3\Big)^2,
\end{equation}
or equivalently,
\begin{equation}\label{u0-lower2}
\a \ge \frac{1}{100A} \Big(\sqrt{9+25(\sqrt{1+4A}-1)^2}-3\Big)^2.
\end{equation}
\item[(ii)] If \(\frac{15}{8}\le \d s<\frac{5}{2}\), then
\[
u_0 > \frac{52}{49}s, \qquad
\text{or, equivalently,} \qquad
\a > \frac{3}{49}.
\]
\end{enumerate}
\end{lemma}

\begin{proof}
The proof of the first part closely follows the contradiction argument introduced in \cite{CEKS1}.
We first observe from \eqref{mu-con} that \(\m>0\).
As the shock profile is strictly monotone on \((\x_0,\infty)\), we may parametrize the profile by \(a=\util\).
Then, with this change of variable, we define
\[
h(a) \coloneqq \util' = \util_\x, \qquad
p(a) \coloneqq
-\l\sqrt{s} (u_0-a)^\frac{1}{2} (a+s)
-\m(u_0-a)(a+s).
\]
Throughout the proof, we regard \(h\) as a function of \(a\) rather than \(\x\), and write \(\util_\x\) instead of \(\util'\) whenever differentiation with respect to \(\x\) is involved.
In terms of these functions, the desired estimate \eqref{RM-ineq_3} is equivalent to
\begin{equation} \label{RM-ineq3_2}
h(a) \ge p(a), \quad \forall a\in(-s,u_0).
\end{equation}

We first analyze the behavior of \(h\) and \(p\) near the endpoints of \((-s,u_0)\).
By their definitions, we have
\begin{equation}\label{h-p}
h(u_0)=p(u_0)=0, \qquad
h(-s)=p(-s)=0.
\end{equation}
To compare their derivatives, we note that 
\begin{equation} \label{hp}
h'(a) = \frac{d\util_\x}{d\util} = \frac{1}{\d} \Big[1 - \frac{1}{2h(a)}(a-s)(a+s)\Big],
\end{equation}
and 
\begin{equation}\label{hpu0ns}
\lim_{a\to u_0-} h'(a)(u_0-a)^\frac{1}{2}
=\frac{1}{2}\sqrt{\frac{u_0^2-s^2}{\d}}, \qquad
h'(-s) = -\frac{2s}{1+\sqrt{1+4\d s}},
\end{equation}
where we recall \cite[(3.7)--(3.9)]{CEKS1}.
On the other hand, a direct differentiation yields that
\[
p'(a) = \frac{\l}{2}\sqrt{s} (u_0-a)^{-\frac{1}{2}}(a+s)
-\l\sqrt{s} (u_0-a)^\frac{1}{2}
+\m(2a+s-u_0).
\]
Consequently, 
\[
\lim_{a\to u_0-} p'(a)(u_0-a)^\frac{1}{2} = \frac{\l}{2}\sqrt{s} (u_0+s), \qquad
p'(-s) = -\l\sqrt{s}(u_0+s)^\frac{1}{2} -\m(u_0+s).
\]
We now compare these derivatives at the endpoints.
Using \eqref{mu-lda}, together with the assumption \(A<\d s\), we obtain
\begin{equation} \label{hppp-u0_2}
\lim_{a\to u_0-} h'(a)(u_0-a)^\frac{1}{2}
=\frac{1}{2}\sqrt{\frac{u_0^2-s^2}{\d}}
<\frac{\l}{2}\sqrt{s} (u_0+s)
=\lim_{a\to u_0-} p'(a)(u_0-a)^\frac{1}{2}.
\end{equation}
Moreover, \eqref{mu-lda} gives 
\[
\l\sqrt{s}(u_0+s)^\frac{1}{2} +\m(u_0+s)
=\frac{2s}{1+\sqrt{1+4A}}.
\]
Since \(A<\d s\), it follows that
\begin{equation} \label{hppp-ns_2}
-h'(-s)=\frac{2s}{1+\sqrt{1+4\d s}}
<\l\sqrt{s}(u_0+s)^\frac{1}{2}
+\m(u_0+s)=-p'(-s).
\end{equation}

We now prove \eqref{RM-ineq3_2} by contradiction.
Suppose that \(h(a)<p(a)\) for some \(a\in(-s,u_0)\).
In view of \eqref{h-p}, \eqref{hppp-u0_2}, and \eqref{hppp-ns_2}, the function \(h-p\) is strictly positive in a neighborhood of each endpoint.
Thus, there exists an interval \((b,c)\subset(-s,u_0)\) such that \(h-p<0\) on \((b,c)\) and
\begin{align*}
&h(b)=p(b), &&h'(b)-p'(b) \le 0\\
&h(c)=p(c), &&h'(c)-p'(c) \ge 0.
\end{align*}
To derive a contradiction, we define an auxiliary function \(g:[-s,u_0]\to\RR\) by
\begin{align*}
g(a) &\coloneqq
2\l\sqrt{s}(u_0-a)^\frac{1}{2}
+2\m(u_0-a)
+(a-s)
-\l^2 \d s (a+s)
-3\l\m\d\sqrt{s}(u_0-a)^\frac{1}{2}(a+s) \\
&\qquad
+2\l^2 \d s (u_0-a)
+4\l\m\d\sqrt{s}(u_0-a)^\frac{3}{2}
-2\m^2\d(u_0-a)(2a+s-u_0).
\end{align*}
At either of the points, where \(h(a)=p(a)\), the identity \eqref{hp} gives 
\begin{align*}
h'(a)-p'(a)
&=\frac{1}{\d}\bigg[1+\frac{a-s}{2\l\sqrt{s}(u_0-a)^\frac{1}{2}+2\m(u_0-a)}\bigg]\\
&\qquad-\frac{\l}{2}\sqrt{s}(u_0-a)^{-\frac{1}{2}} (a+s)
+\l\sqrt{s}(u_0-a)^\frac{1}{2}
-\m(2a+s-u_0).
\end{align*}
A direct calculation therefore shows that 
\begin{align*}
g(b) = \Big(2\l \d \sqrt{s} (u_0-b)^\frac{1}{2} + 2\m\d(u_0-b)\Big) (h'(b)-p'(b)) \le0,\\
g(c) = \Big(2\l \d \sqrt{s} (u_0-c)^\frac{1}{2} + 2\m\d(u_0-c)\Big) (h'(c)-p'(c)) \ge0.
\end{align*}
Here, we have used that \(\l>0\) and \(\m>0\).
Next, we determine the signs of \(g\) at the endpoints.
By \eqref{mu-lda} and \(A<\d s\), 
\[
g(u_0) = (u_0-s) -\l^2 \d s (u_0+s)
= (u_0-s) - \frac{\d s}{A} (u_0-s) <0.
\]
Moreover, using 
\[
\l\sqrt{s}(u_0+s)^\frac{1}{2}
+\m(u_0+s)
=\frac{2s}{1+\sqrt{1+4A}}
\]
and 
\begin{align*}
g(-s)
&=2\Big(\l\sqrt{s}(u_0+s)^\frac{1}{2}
+\m(u_0+s)\Big)
+2\l\d\sqrt{s} (u_0+s)^\frac{1}{2} \Big(\l\sqrt{s}(u_0+s)^\frac{1}{2}
+\m(u_0+s)\Big)\\
&\qquad
+2\m\d (u_0+s)\Big(\l\sqrt{s}(u_0+s)^\frac{1}{2}
+\m(u_0+s)\Big)
-2s,
\end{align*}
we obtain
\begin{align*}
g(-s)
&=\frac{2s}{1+\sqrt{1+4A}}
\Big(2 + \frac{4\d s}{1+\sqrt{1+4A}}\Big)
-2s\\
&>\frac{2s}{1+\sqrt{1+4A}}
\Big(2 + \frac{4A}{1+\sqrt{1+4A}}\Big)
-2s =0.
\end{align*}
On the other hand, differentiating \(g\) twice, we obtain 
\begin{align*}
g''(a)
&=8\m^2 \d
+\frac{\l\sqrt{s}}{4(u_0-a)^\frac{3}{2}} \Big[24\m\d(u_0-a) + 3\m\d(a+s) -2 \Big]\\
&=8\m^2 \d
+\frac{\l\sqrt{s}}{4(u_0-a)^\frac{3}{2}} \Big[21\m\d(u_0-a) + 3\m\d(u_0+s) -2 \Big].
\end{align*}
Under the assumption \eqref{mu-con}, the right-hand side is strictly positive.
Thus, \(g\) is strictly convex. 
The convexity implies that 
\[
g(c) \le \frac{u_0-c}{u_0-b} \cdot g(b) + \frac{c-b}{u_0-b} \cdot g(u_0) < 0,
\]
which yields a contradiction.
Therefore, we conclude that \eqref{RM-ineq3_2} and \eqref{RM-ineq_3} hold.

We now turn to the proof of the lower bound \eqref{u0-lower1} (or \eqref{u0-lower2}).
As in the proof of \eqref{alpha}, we make use of the effective energy together with the approximation of the shock derivative \eqref{RM-ineq_3} as follows:
\begin{align*}
\frac{1}{6}(2s-u_0)(u_0+s)^2
&=E(+\infty)-E(\x_0)
=\int_{\x_0}^\infty (\util')^2 d\x\\
&\le \l \sqrt{s} \int_{\x_0}^\infty (u_0-\util)^\frac{1}{2} (\util+s) (-\util')d\x
+\m \int_{\x_0}^\infty (u_0-\util) (\util+s) (-\util')d\x\\
&= \l \sqrt{s} \int_{-s}^{u_0} (u_0-\util)^\frac{1}{2} (\util+s) d\util
+\m \int_{-s}^{u_0} (u_0-\util) (\util+s) d\util\\
&=\frac{4}{15}\l\sqrt{s}(u_0+s)^\frac{5}{2}
+\frac{\m}{6}(u_0+s)^3.
\end{align*}
Then, the choice of \(\l\) and \(\m\) in \eqref{mu-lda} yields that
\[
2s-u_0
\le \frac{3\sqrt{s}}{5\sqrt{A}} (u_0-s)^\frac{1}{2}
+\frac{2s}{1+\sqrt{1+4A}},
\]
which leads us to obtain 
\[
1-\a \le \frac{3\sqrt{\a}}{5\sqrt{A}} + \frac{2}{1+\sqrt{1+4A}}.
\]
This implies \eqref{u0-lower2} and \eqref{u0-lower1}.

\vspace{2mm}
The remainder of the proof is devoted to part \textit{(ii)}.
We emphasize that the condition \eqref{mu-con} imposed in part \textit{(i)} is no longer assumed here.
The key observation is that, for a suitable choice of \(A\), this condition follows from the negation of the desired conclusion.

To this end, we set \(A=\frac{3}{4}\) and suppose, on the contrary, that \(\a\le \frac{3}{49}\).\\
Then, since \(\d s\ge \frac{15}{8} > \frac{7}{4}\), we have 
\[
\m \d (u_0+s)
=\d s \left(\frac{2}{1+\sqrt{1+4A}}-\frac{\sqrt{\a}}{\sqrt{A}}\right)
> \frac{7}{4} \left(\frac{2}{3}-\frac{2}{7}\right)
= \frac{2}{3}.
\]
Thus, the condition \eqref{mu-con} is satisfied, and we use \eqref{u0-lower2} to obtain 
\[
\a \ge \frac{1}{75} \big(\sqrt{34}-3\big)^2 > \frac{3}{49},
\]
which contradicts our assumption and completes the proof.
\end{proof}

We conclude this section with a brief remark on the bounds for \(u_0\).
Since the right-hand sides of \eqref{u0-upper} and \eqref{u0-lower1} have exactly the same form, one might at first glance expect to obtain the exact value of \(u_0\) by letting \(A\) approach \(\d s\) from above and below, respectively.
However, while \eqref{u0-upper} holds for all \(A>\d s\), the validity of \eqref{u0-lower1} for \(0<A<\d s\) is subject to the additional condition \eqref{mu-con}.
In particular, there is no guarantee that \eqref{mu-con} is satisfied for values of \(A\) arbitrarily close to \(\d s\) from below.
Thus, the two bounds do not yield an exact formula for \(u_0\).

\section{Proof of Theorems \ref{thm:main} and \ref{thm:rate}}\label{sec:pfofmain}
\setcounter{equation}{0}
\subsection{Preliminary Estimates}
Our strategy for proving Theorem \ref{thm:main} is to split the integrals at \(\x_0\), where the shock profile attains its rightmost local maximum.
In this subsection, we first establish an estimate on the right half-line \((\x_0,\infty)\) in Proposition \ref{prop:f1} and then derive the moment bounds needed on the left half-line \((-\infty,\x_0)\) in Proposition \ref{prop:f234}.

\vspace{2mm}
We first consider the right half-line \((\x_0,\infty)\), on which the shock profile is strictly decreasing.
The key ingredients in the proof of Proposition \ref{prop:f1} are the weighted Poincar\'e inequalities in Lemmas \ref{lem:KV} and \ref{lem:poincare}.
The estimate \eqref{RM-ineq_2} for the shock derivative gives rise to the weights appearing in these inequalities.
The proposition shows that the squared \(L^2\)-norm of the perturbation with weight \((-\util')\) is controlled by the dissipation term and the squared average term.
The new weight in Lemma \ref{lem:poincare} allows us to make more effective use of the available dissipation and thus cover a wider range of \(\d s\).

\begin{proposition}\label{prop:f1}
If \(\frac{1}{4}<\d s<\frac{5}{2}\), then the following holds:
\begin{equation}\label{f1}
-\frac{1}{2}\int_{\x_0}^\infty (u^X-\util)^2 \util' d\x
\le \frac{100}{101}\int_{\x_0}^\infty \big((u^X-\util)_\x\big)^2 d\x 
+ \frac{1}{2(u_0+s)} \left(\int_{\x_0}^\infty (u^X-\util) \util' d\x\right)^2.
\end{equation}
\end{proposition}

\begin{proof}
To begin with, we recall \(u_0=(1+\a)s\).
The bounds established in Lemmas \ref{prop:RM} and \ref{lem:lbu0} imply that
\begin{equation}\label{31100}
\a < \frac{1}{3}, \qquad \text{whenever} \quad \frac{1}{4}<\d s <\frac{5}{2},
\end{equation}
and 
\begin{equation}\label{31100-2}
\frac{3}{49} <\a < \frac{1}{3}, \qquad \text{whenever} \quad \frac{15}{8}\le\d s <\frac{5}{2}.
\end{equation}

To apply the Poincar\'e inequalities, we rewrite the above terms with respect to the following variable.
In particular, on the rightmost decreasing interval \((\x_0,\infty)\), we introduce
\begin{equation}\label{utoy}
y=y(\x) \coloneqq \frac{\util(\x)+s}{u_0+s}, \qquad
\frac{dy}{d\x} = \frac{\util'(\x)}{u_0+s}.
\end{equation}
Note that \(y\) decreases from \(1\) to \(0\), as \(\x\) increases from \(\x_0\) to \(+\infty\).
We also denote 
\[
w(y) \coloneqq (u^X-\util)(\x), \qquad
\wbar \coloneqq \int_0^1 w(y) dy.
\]
Then, the dissipation term can be estimated as follows.
Using \eqref{utoy} and \eqref{RM-ineq_2}, with the aid of the weighted Poincar\'e inequalities, we obtain
\begin{align*}
\int_{\x_0}^\infty \big((u^X-\util)_\x\big)^2 d\x
&=\frac{1}{u_0+s}\int_0^1 (w_y)^2 (-\util')dy\\
&\ge \int_0^1 (w_y)^2 \left(\l \sqrt{s} \sqrt{u_0+s} \cdot y\sqrt{1-y}
+\m(u_0+s) \cdot y(1-y)\right) dy\\
&\ge \left(\frac{14}{5}\l \sqrt{s} \sqrt{u_0+s}+2\m(u_0+s)\right)
\int_0^1 \left(w(y)-\wbar\right)^2 dy\\
&= \left(\frac{4\sqrt{s}}{5\sqrt{A}}\sqrt{u_0-s}+\frac{4s}{1+\sqrt{1+4A}}\right)
\int_0^1 \left(w(y)-\wbar\right)^2 dy,
\end{align*}
where the definitions of \(\l\) and \(\m\) are given in \eqref{mu-lda}.
Set 
\[
\Gamma(A,\a) \coloneqq \frac{1}{2+\a}\left(\frac{4\sqrt{\a}}{5\sqrt{A}}+\frac{4}{1+\sqrt{1+4A}}\right).
\]
Then, the dissipation term has the following lower bound:
\begin{equation}\label{diffusion}
\int_{\x_0}^\infty \big((u^X-\util)_\x\big)^2 d\x 
\ge (u_0+s) \Gamma(A,\a)\int_0^1 \left(w(y)-\wbar\right)^2 dy.
\end{equation}

In what follows, we establish the lower bound of \(\Gamma(A,\a)\) by \eqref{31100} and \eqref{31100-2}.
To this end, we split the parameter range into two subintervals: \(\frac{1}{4}<\d s<\frac{15}{8}\) and \(\frac{15}{8}\le \d s <\frac{5}{2}\).

Assume that \(\frac{1}{4}<\d s<A\le\frac{15}{8}\).
A direct calculation, together with \eqref{31100}, shows that 
\[
\frac{4}{5}\sqrt{\frac{8\a}{15}} \ge \frac{2\a}{1+\sqrt{\frac{17}{2}}}.
\]
Then, we obtain 
\[
\Gamma(A,\a) \ge \Gamma\left(\frac{15}{8},\a\right)
=\frac{1}{2+\a}\left(\frac{4}{5}\sqrt{\frac{8\a}{15}}+\frac{4}{1+\sqrt{\frac{17}{2}}}\right)
\ge\frac{2}{1+\sqrt{\frac{17}{2}}} > \frac{101}{200}.
\]

We consider the remaining case, i.e., assume that \(\frac{15}{8}\le \d s<A\le \frac{5}{2}\).
We first note that
\[
\Gamma(A,\a) \ge \Gamma\left(\frac{5}{2},\a\right)
=\frac{1}{2+\a}\left(\frac{4}{5}\sqrt{\frac{2\a}{5}}+\frac{4}{1+\sqrt{11}}\right).
\]
Then, we define a function \(f\) by 
\[
f(\a)\coloneqq \frac{4}{5}\sqrt{\frac{2\a}{5}}+\frac{4}{1+\sqrt{11}} - \frac{101}{200}(2+\a),
\]
and thanks to \eqref{31100-2}, it suffices to observe its sign on the interval \(\big(\frac{3}{49},\frac{1}{3}\big)\).
By an elementary calculation, we can readily see that \(f\) is strictly positive on the interval.
Note that this positivity fails without the lower bound of \(\a\) established in Lemma \ref{lem:lbu0}.
Thus, it holds in both cases that 
\begin{equation}\label{Gammalb}
\Gamma(A,\a) > \frac{101}{200}.
\end{equation}

Under the change of variables \eqref{utoy}, we also find that 
\begin{align*}
-\int_{\x_0}^\infty (u^X-\util)^2 \util' d\x
&=(u_0+s) \int_0^1 w^2 dy,\\
\int_{\x_0}^\infty (u^X-\util) \util' d\x
&=-(u_0+s) \int_0^1 w dy
=-(u_0+s) \wbar.
\end{align*}
Combining this with \eqref{diffusion} and \eqref{Gammalb}, we obtain
\begin{align*}
\frac{200}{101}\int_{\x_0}^\infty \big((u^X-\util)_\x\big)^2 d\x 
&\ge (u_0+s) \int_0^1 w^2 dy - (u_0+s)\left(\int_0^1 w dy\right)^2\\
&= -\int_{\x_0}^\infty (u^X-\util)^2 \util' d\x
- \frac{1}{u_0+s} \left(\int_{\x_0}^\infty (u^X-\util) \util' d\x\right)^2.
\end{align*}
This immediately implies the desired conclusion and completes the proof.
\end{proof}

We turn to the left half-line \((-\infty,\x_0)\), where the shock profile exhibits infinitely many oscillations.
The inductive argument in \cite{CEKS1} treated successive intervals of monotonicity separately and utilized the non-positive contribution of the second term on the right-hand side of \eqref{key1} on shock increasing intervals.
Here, we estimate the contribution of the entire oscillatory tail all at once, so the increasing intervals require no separate treatment.
This requires control of both the \(L^2\)-norm of \((\util-s)\) and the first moment of \((\util-s)^2\) about \(\x_0\), as in \eqref{f2} and \eqref{f3}, respectively.
These will guarantee that the dissipation on the left half-line is strong enough to absorb the associated bad terms.
The proof is inspired by the multiplier argument of \cite{CEKS1}.

\begin{proposition}\label{prop:f234}
Let \(\a>0\) satisfy \(u_0=(1+\a)s\).
If \(\frac{1}{4}<\d s<\frac{5}{2}\), then the following holds:
\begin{align}
\int_{-\infty}^{\x_0} (\util-s)^2 d\x
&< \frac{5}{2}s \a^2,\label{f2}\\
\int_{-\infty}^{\x_0} (\x_0-\x)(\util-s)^2 d\x
&< \frac{11}{2} \a^2. \label{f3}
\end{align}
It therefore holds that
\begin{equation}\label{f4}
\frac{1}{2(u_0-s)}\int_{-\infty}^{\x_0} (\util-s)^2 d\x
+\left(\frac{1}{2}\int_{-\infty}^{\x_0} (\x_0-\x)(\util-s)^2 d\x\right)^{\frac{1}{2}}
<\frac{100}{101}.
\end{equation}
\end{proposition}

\begin{proof}
The first step of the proof is to find a lower bound of the shock profile on the left of \(\x_0\).
To this end, using the definition of \(E\) in \eqref{t1} and its monotonicity, we observe that 
\[
E(\x_0) - E(\x)
=\frac{1}{6}(u_0-s)^3 + \frac{s}{2} (u_0-s)^2
-\frac{1}{6}(\util-s)^3 - \frac{s}{2} (\util-s)^2
-\frac{\d}{2}(\util')^2
\ge 0,
\]
for any \(\x\le\x_0\).
We discard the last term and then replace \(u_0\) with \((1+\a)s\) to find that 
\[
\frac{1}{6}(\util-s)^3 + \frac{s}{2} (\util-s)^2
\le \frac{s^3}{6}\a^2(3+\a).
\]
Note that the function \(f(x)=\frac{1}{6}x^3+\frac{s}{2}x^2\) attains its minimum on \((-2s,\infty)\) at \(x=0\).\\
Since a direct calculation shows that 
\[
\frac{1}{2}\left(\frac{2}{5}\right)^2-\frac{1}{6}\left(\frac{2}{5}\right)^3
>\frac{1}{2}\left(\frac{1}{3}\right)^2+\frac{1}{6}\left(\frac{1}{3}\right)^3,
\]
the shock profile must satisfy \(\util-s > -\frac{2}{5}s\), and thus we obtain the following lower bound:
\begin{equation}\label{1320}
\frac{3}{5}s < \util(\x) \le u_0, \qquad \forall \x \le \x_0.
\end{equation}

We now prove the desired estimates in Proposition \ref{prop:f234}.
We use the multiplier argument of \cite[Proposition 4.2]{CEKS1} to estimate both the \(L^2\)-norm of \((\util-s)\) on \((-\infty,\x_0)\) and the first moment of \((\util-s)^2\) about \(\x_0\).
Before we proceed any further, we recall \eqref{t0}:
\begin{equation}\label{t0-r}
\util' -\d\util'' = \frac{1}{2}(\util^2-s^2).
\end{equation}

\bpf{f2}
We begin by multiplying \eqref{t0-r} by \(2(\util-s)\) and integrating over \((-\infty,\x_0)\):
\begin{align*}
\int_{-\infty}^{\x_0} (\util-s)^2(\util+s) d\x
&=2\int_{-\infty}^{\x_0} (\util' - \d\util'') (\util-s) d\x \\
&=2\Big[(\util-s-\d\util')(\util-s)\Big]_{-\infty}^{\x_0}
-2\int_{-\infty}^{\x_0} (\util-s)\util' d\x
+2\d \int_{-\infty}^{\x_0} (\util')^2 d\x\\
&=(u_0-s)^2
+2\d \int_{-\infty}^{\x_0} (\util')^2 d\x.
\end{align*}
Then, recalling \eqref{t1} and \eqref{t2}, we obtain 
\begin{equation}\label{E-E}
\int_{-\infty}^{\x} (\util')^2 d\x
=E(\x)-E(-\infty) = \frac{1}{6}(\util-s)^3 + \frac{s}{2} (\util-s)^2 + \frac{\d}{2} (\util')^2.
\end{equation}
When we evaluate this at \(\x=\x_0\), the choice of \(\a\) gives that
\begin{equation}\begin{aligned}\label{umsups}
\int_{-\infty}^{\x_0} (\util-s)^2 (\util+s) d\x
&=(u_0-s)^2 + 2\d \big(E(\x_0)-E(-\infty)\big)\\
&=s^2 \a^2 + 2\d s^3 \left(\frac{\a^2}{2}+\frac{\a^3}{6}\right)
=s^2 \a^2 \bigg(1+ \left(1+\frac{\a}{3}\right)\d s\bigg).
\end{aligned}\end{equation}
By \eqref{1320}, we have \(\util+s>\frac{8}{5}s\) on \((-\infty,\x_0)\).
Using \(\a<\frac{1}{3}\) from \eqref{31100} and \(\d s<\frac{5}{2}\), we obtain
\begin{align*}
\int_{-\infty}^{\x_0} (\util-s)^2 d\x
&\le \frac{5}{8s}\int_{-\infty}^{\x_0} (\util-s)^2 (\util+s) d\x\\
&< \frac{5}{8} \left[1+ \left(1+\frac{1}{9}\right)\frac{5}{2}\right] s \a^2
=\frac{85}{36}s \a^2
<\frac{5}{2}s \a^2.
\end{align*}
This proves \eqref{f2}.

\bpf{f3}
To estimate the first moment, we first multiply \eqref{t0-r} by \(2(\x_0-\x)(\util-s)\) and integrate the resulting equation over \((-\infty,\x_0)\) to observe that
\begin{align*}
\int_{-\infty}^{\x_0} (\x_0-\x) (\util-s)^2 (\util+s) d\x
&=2\int_{-\infty}^{\x_0} (\x_0-\x)(\util-s)\util' d\x
-2\d \int_{-\infty}^{\x_0} (\x_0-\x)(\util-s)\util'' d\x\\
&=\int_{-\infty}^{\x_0} (\util-s)^2 d\x
-2\d \int_{-\infty}^{\x_0} (\util-s)\util' d\x
+2\d \int_{-\infty}^{\x_0} (\x_0-\x)(\util')^2 d\x\\
&=\int_{-\infty}^{\x_0} (\util-s)^2 d\x
-\d(u_0-s)^2
+2\d \int_{-\infty}^{\x_0} (\x_0-\x)(\util')^2 d\x.
\end{align*}
To evaluate the last term on the right-hand side, we first consider the following decomposition: 
\[
(\util-s)^3
=(\util-s)^2(\util+s)
-2s(\util-s)^2.
\]
Then, \eqref{E-E} and \eqref{umsups} give 
\begin{align*}
\int_{-\infty}^{\x_0} \Big(E(\x)-E(-\infty)\Big) d\x
&=\frac{1}{6}\int_{-\infty}^{\x_0} (\util-s)^2(\util+s) d\x
+\frac{s}{6}\int_{-\infty}^{\x_0} (\util-s)^2 d\x
+\frac{\d}{2} \Big(E(\x_0)-E(-\infty)\Big)\\
&=\frac{1}{6}(u_0-s)^2
+\frac{s}{6}\int_{-\infty}^{\x_0} (\util-s)^2 d\x
+\frac{5\d}{6} \Big(E(\x_0)-E(-\infty)\Big).
\end{align*}
Combining the above estimates, we find that
\begin{align*}
&\int_{-\infty}^{\x_0} (\x_0-\x) (\util-s)^2 (\util+s) d\x
=\int_{-\infty}^{\x_0} (\util-s)^2 d\x
-\d(u_0-s)^2
+2\d \int_{-\infty}^{\x_0} (\x_0-\x)(\util')^2 d\x\\
&\hspace{35mm}=\int_{-\infty}^{\x_0} (\util-s)^2 d\x
-\d(u_0-s)^2
+2\d \int_{-\infty}^{\x_0} \Big(E(\x)-E(-\infty)\Big) d\x\\
&\hspace{35mm}=-\frac{2\d}{3}(u_0-s)^2
+\left(1+\frac{\d s}{3}\right)\int_{-\infty}^{\x_0} (\util-s)^2 d\x
+\frac{5\d^2}{3} \Big(E(\x_0)-E(-\infty)\Big).
\end{align*}
Now, using the definition of \(\a\) and \eqref{E-E}, we obtain 
\[
\int_{-\infty}^{\x_0} (\x_0-\x) (\util-s)^2 (\util+s) d\x
=-\frac{2\d s^2}{3} \a^2
+\left(1+\frac{\d s}{3}\right)\int_{-\infty}^{\x_0} (\util-s)^2 d\x
+\frac{5\d^2 s^3}{18} \a^2(3+\a),
\]
and hence the fact that \(\util+s >\frac{8}{5}s\) and \eqref{f2} give
\begin{align*}
\int_{-\infty}^{\x_0} (\x_0-\x) (\util-s)^2 d\x
&\le \frac{5\a^2}{8} \left(-\frac{2}{3}\d s +\frac{5}{18} (\d s)^2 (3+\a)
+\left(1+\frac{\d s}{3}\right)\frac{5}{2} \right)\\
&= \frac{5\a^2}{8} \left(\frac{5}{2}
+\frac{1}{6} \d s
+\frac{5}{18} (\d s)^2 (3+\a)\right).
\end{align*}
The last expression is increasing in both \(\d s\) and \(\a\).
Thus, plugging in \(\frac{5}{2}\) and \(\frac{1}{3}\) in place of \(\d s\) and \(\a\) respectively, we have 
\[
\int_{-\infty}^{\x_0} (\x_0-\x) (\util-s)^2 d\x
<\frac{1175}{216}\a^2
<\frac{11}{2} \a^2,
\]
which proves \eqref{f3}.

\bpf{f4}
Finally, combining \eqref{f2} and \eqref{f3} and using \(u_0=(1+\a)s\), we obtain 
\[
\frac{1}{2(u_0-s)}\int_{-\infty}^{\x_0} (\util-s)^2 d\x
+\left(\frac{1}{2}\int_{-\infty}^{\x_0} (\x_0-\x)(\util-s)^2 d\x\right)^{\frac{1}{2}}
\le \left(\frac{5}{4}+\frac{\sqrt{11}}{2}\right)\a
<\frac{5+2\sqrt{11}}{12}
<\frac{100}{101},
\]
where we used \(\a<\frac{1}{3}\).
This proves \eqref{f4} and completes the proof of Proposition \ref{prop:f234}.
\end{proof}

\subsection{Proof of Theorem \ref{thm:main}}
Finally, we combine the estimates from Propositions \ref{prop:f1} and \ref{prop:f234} to prove Theorem \ref{thm:main}.
Let \(w\coloneqq u^X-\util \in H^1(\RR)\) be the (shifted) perturbation.
Note that we previously used \(w\) to denote the perturbation as a function of the bounded variable \(y\) in \eqref{utoy}.
Here, we use the same notation for the perturbation as a function of the original variable \(\x\) without confusion.
By a standard density argument, it suffices to consider \(w\in\Ccal_c^\infty(\RR)\).
Since such \(w\) vanishes near the left far-field, no boundary term arises at \(-\infty\) when we integrate by parts below.

We claim that the bad term (the second term on the right-hand side of \eqref{key1}, which may be positive) is controlled by the squared average term and the dissipation term as follows:
\begin{equation}\label{claim}
-\frac{1}{2}\int_\RR w^2 \util' d\x
\le \frac{1}{4s}\left(\int_\RR w\util' d\x\right)^2
+\frac{100}{101} \int_\RR (w_\x)^2 d\x
\end{equation}
To estimate the bad term and verify the above claim, we split the integral at \(\x_0\), where the shock profile attains its rightmost local maximum, and tackle the two half-lines separately.
On the right half-line \((\x_0,\infty)\), we apply Proposition \ref{prop:f1} directly.
On the left half-line \((-\infty,\x_0)\), we combine Proposition \ref{prop:f234} with an additional observation.

\vspace{2mm}
First of all, we use integration by parts to rewrite the bad term on the left half-line as follows: 
\begin{align*}
-\frac{1}{2}\int_{-\infty}^{\x_0} w^2 \util' d\x
&=-\frac{1}{2}\Big[w^2 (\util-s)\Big]_{-\infty}^{\x_0}
+\frac{1}{2}\int_{-\infty}^{\x_0} (\util-s) (w^2)_\x d\x\\
&=-\frac{1}{2}(u_0-s)(w(\x_0))^2
+\int_{-\infty}^{\x_0} (\util-s)w w_\x d\x. 
\end{align*}
Since we do not impose any smallness condition on the perturbation, the absolute value of \(w(\x_0)\) can be arbitrarily large.
However, since \(u_0>s\), the first term on the right-hand side itself has non-positive contribution.
Then, using the first term as a good term, we proceed as follows:
\begin{align*}
-\frac{1}{2}\int_{-\infty}^{\x_0} w^2 \util' d\x
&=-\frac{1}{2}(u_0-s)(w(\x_0))^2
+w(\x_0)\int_{-\infty}^{\x_0} (\util-s) w_\x d\x
+\int_{-\infty}^{\x_0} (\util-s)\big(w-w(\x_0)\big)w_\x d\x\\
&=-\frac{1}{2}(u_0-s)\left(w(\x_0)-\frac{1}{u_0-s}\int_{-\infty}^{\x_0} (\util-s) w_\x d\x\right)^2\\
&\qquad
+\frac{1}{2(u_0-s)}\left(\int_{-\infty}^{\x_0} (\util-s) w_\x d\x\right)^2
+\int_{-\infty}^{\x_0} (\util-s)\big(w-w(\x_0)\big)w_\x d\x,
\end{align*}
where the first term on the right-hand side is non-positive, the second is non-negative, and the third has no definite sign.
Then, the second and third terms are bounded as follows:
\[
\left(\int_{-\infty}^{\x_0} (\util-s) w_\x d\x\right)^2
\le \left(\int_{-\infty}^{\x_0} (\util-s)^2 d\x\right) \int_{-\infty}^{\x_0} (w_\x)^2 d\x.
\]
Moreover, since we have
\[
\abs{w(\x)-w(\x_0)}
\le \int_{\x}^{\x_0} \abs{w_\x} d\x
\le \sqrt{(\x_0-\x)\int_{\x}^{\x_0} (w_\x)^2 d\x}, \qquad \forall \x \le \x_0,
\]
letting \(\Dcal(\x)\coloneqq \int_{\x}^{\x_0} (w_\x)^2 d\x\) (and so \(\rd_\x \Dcal = -(w_\x)^2\)), we obtain
\begin{align*}
\int_{-\infty}^{\x_0} (\util-s)\big(w-w(\x_0)\big)w_\x d\x
&\le \left(\int_{-\infty}^{\x_0} (\x_0-\x)(\util-s)^2 d\x\right)^{\frac{1}{2}}
\left(\int_{-\infty}^{\x_0} \Dcal(\x) (w_\x(\x))^2 d\x\right)^{\frac{1}{2}}\\
&= \left(\int_{-\infty}^{\x_0} (\x_0-\x)(\util-s)^2 d\x\right)^{\frac{1}{2}}
\left(-\int_{-\infty}^{\x_0} \Dcal \rd_\x \Dcal d\x\right)^{\frac{1}{2}}\\
&= \left(\int_{-\infty}^{\x_0} (\x_0-\x)(\util-s)^2 d\x\right)^{\frac{1}{2}}
\cdot \frac{1}{\sqrt{2}}\int_{-\infty}^{\x_0} (w_\x)^2 d\x.
\end{align*}
Thus, gathering the estimates above and using \eqref{f4}, we find that
\begin{equation}\begin{aligned}\label{L-ray}
-\frac{1}{2}\int_{-\infty}^{\x_0} w^2 \util' d\x
&\le
-\frac{1}{2}(u_0-s)\left(w(\x_0)-\frac{1}{u_0-s}\int_{-\infty}^{\x_0} (\util-s) w_\x d\x\right)^2\\
&+\Bigg[\frac{1}{2(u_0-s)}\left(\int_{-\infty}^{\x_0} (\util-s)^2 d\x\right)
+\left(\frac{1}{2}\int_{-\infty}^{\x_0} (\x_0-\x)(\util-s)^2 d\x\right)^{\frac{1}{2}}\Bigg]
\int_{-\infty}^{\x_0} (w_\x)^2 d\x\\
&\le 
-\frac{1}{2}(u_0-s)\left(w(\x_0)-\frac{1}{u_0-s}\int_{-\infty}^{\x_0} (\util-s) w_\x d\x\right)^2
+\frac{100}{101}\int_{-\infty}^{\x_0} (w_\x)^2 d\x.
\end{aligned}\end{equation}
Note that the first term on the right-hand side is non-positive, while the second term can be absorbed by the dissipation term in \eqref{key1}.

\vspace{2mm}
We now recall Proposition \ref{prop:f1}: 
\begin{equation}\label{R-ray}
-\frac{1}{2}\int_{\x_0}^\infty w^2 \util' d\x
\le \frac{100}{101}\int_{\x_0}^\infty \big(w_\x\big)^2 d\x 
+ \frac{1}{2(u_0+s)} \left(\int_{\x_0}^\infty w \util' d\x\right)^2.
\end{equation}
The dissipation term in \eqref{key1} also absorbs the first term.
Hence, to apply Proposition \ref{prop:f1}, it is crucial to estimate the second term.
Since we have the good term in \eqref{L-ray} at our disposal, we proceed as follows:
\begin{align*}
\int_{\x_0}^\infty w\util' d\x
&=\int_\RR w\util' d\x
-\int_{-\infty}^{\x_0} w\util' d\x\\
&=\int_\RR w\util' d\x
- \left( \Big[w(\util-s)\Big]_{-\infty}^{\x_0}
- \int_{-\infty}^{\x_0} (\util-s) w_\x d\x\right)\\
&=\int_\RR w\util' d\x
-(u_0-s) \left(w(\x_0)-\frac{1}{u_0-s}\int_{-\infty}^{\x_0} (\util-s) w_\x d\x\right).
\end{align*}
This together with Young's inequality implies that 
\[
\frac{1}{2(u_0+s)} \left(\int_{\x_0}^\infty w\util' d\x\right)^2
\le \frac{1}{4s}\left(\int_\RR w\util' d\x\right)^2
+\frac{1}{2}(u_0-s)\left(w(\x_0)-\frac{1}{u_0-s}\int_{-\infty}^{\x_0} (\util-s) w_\x d\x\right)^2,
\]
where the coefficients are sharp and the second term on the right-hand side can be cancelled with the good term in \eqref{L-ray}.
Thus, using \eqref{L-ray} and \eqref{R-ray}, we obtain \eqref{claim}.

\vspace{2mm}
Lemma \ref{lem:RHS} and the definition of the shift \eqref{X-def} imply 
\begin{align*}
\frac{d}{dt} \left(\frac{1}{2}\int_\RR w^2 d\x\right)
&=\dot{X}(t) \int_\RR w \util'd\x
-\frac{1}{2}\int_\RR w^2 \util' d\x
- \int_\RR (w_\x)^2 d\x\\
&=-\frac{M}{2s} \left(\int_\RR w \util'd\x\right)^2
-\frac{1}{2}\int_\RR w^2 \util' d\x
- \int_\RR (w_\x)^2 d\x.
\end{align*}
Then, taking \(M> \frac{1}{2}\) and using \eqref{claim}, we obtain 
\begin{equation}\label{contraction}
\frac{d}{dt} \left(\frac{1}{2}\int_\RR w^2 d\x\right)
+\frac{2s(M-\frac{1}{2})}{M^2} |\dot{X}|^2
+\frac{1}{101}\int_\RR (w_\x)^2 d\x
\le 0,
\end{equation}
which gives \eqref{L2-stable}.
Moreover, \eqref{X-def} and \eqref{L2-stable} yield a uniform bound on \(\dot{X}\), so the shift is globally Lipschitz.
To deduce the time-asymptotic stability in \(L^p\) for \(p>2\), we use the argument in the proof of \cite[Theorem 2.3]{BBHY-JDE25}.
The passage from contraction to time-asymptotic stability is independent of the spectral assumptions in \cite{BBHY-JDE25}.
Since all the estimates needed for this step hold in the present setting, we omit the details.
Moreover, since the oscillatory shock profile has finite total variation, \eqref{timeasy} with \(p=\infty\) gives 
\[
\int_\RR |\util'| d\x
\abs{w}_{L^\infty(\RR)} \longrightarrow 0, \qquad \text{as } t\to\infty.
\]
The choice of the shift \eqref{X-def} then yields \(\dot{X}(t)\to 0\).

\vspace{2mm}
We now prove time-asymptotic stability in \(L^2(\RR)\).
To this end, we carefully design a weight function that yields a uniform \(L^2\) bound for \(t\ge T\).

By the asymptotic stability in \(L^\infty\) and the definition of the shift, we first fix \(T>0\) such that
\[
\norm{w(t,\cdot)}_{L^\infty(\RR)} + |\dot{X}(t)|
\le \frac{s}{8}, \qquad
\forall t\ge T.
\]
Let \(\{R_n\}_{n\in\NN}\) be an increasing sequence satisfying \(R_n\ge 2^n\).
Then, we set 
\[
q_n(\x)\coloneqq \frac{\x^2}{R_n^2 + \x^2}, \qquad
f_n(\x)\coloneqq q_n(\x) (w(T,\x))^2.
\]
Since \(q_n(\x)\to 0\) for each \(\x\in\RR\) and \(0\le f_n\le {w(T,\cdot)}^2 \in L^1(\RR)\), the dominated convergence theorem gives \(\int_\RR f_n(\x) d\x \to 0\).
Taking a subsequence and relabeling it, we may therefore assume that 
\[
\int_\RR q_n(\x) (w(T,\x))^2 d\x \le 2^{-n}, \qquad
\forall n\in\NN.
\]
Then, we define 
\[
a(\x) \coloneqq 1+\sum_{n=1}^\infty q_n(\x).
\]
Note that the weight function \(a\) is even and strictly increasing to infinity with \(\abs{\x}\).
Moreover, the monotone convergence theorem implies 
\begin{equation}\label{aw2T}
\int_\RR a(\x) (w(T,\x))^2 d\x < \infty.
\end{equation}

To proceed further, we need to observe the derivative bounds for the weight \(a\).
It is clear that the series and its first three derivative series converge locally uniformly since \(R_n\ge 2^n\), and thus term-by-term differentiation can be justified.
Then, a direct calculation yields 
\[
a(\x) \le 1+\x^2, \qquad
\abs{a'(\x)} \le 1, \qquad \forall \x\in\RR,
\]
and 
\[
\abs{a''(\x)} \le \frac{3}{\abs{\x}}\abs{a'(\x)}, \qquad
\abs{a'''(\x)} \le \frac{12}{\abs{\x}^2}\abs{a'(\x)}, \qquad \forall \x\neq 0.
\]

We now perform an energy estimate with the weight \(a\).
The following calculation can be justified by first replacing \(a\) with \(a_N = 1+\sum_{n=1}^N q_n\), since the estimates below are uniform in \(N\) and \(a_N\uparrow a\).
Multiplication of the equation for \(w\) by \(aw\) and integration by parts yield
\begin{equation}\begin{aligned}\label{aw2}
\frac{1}{2}\frac{d}{dt}\int_\RR a w^2 d\x
&=\dot{X}\int_\RR aw\util' d\x
-\int_\RR a (w_\x)^2 d\x
-\frac{3}{2}\d \int_\RR a' (w_\x)^2 d\x\\
&\qquad
+\frac{1}{2} \int_\RR \big(a'' + \d a''' + a'(\util-\dot{X}) -a \util'\big) w^2 d\x
+\frac{1}{3} \int_\RR a' w^3 d\x.
\end{aligned}\end{equation}
Here the shift acts on the solution \(u\), whereas in \cite[Appendix B]{CEKS1} it acts on the shock profile.
Under the present convention, the transport term \(\dot{X} w_\x\) contributes \(-\frac{1}{2}\dot{X}\int_\RR a' w^2 d\x\) to \eqref{aw2}.

We claim that
\begin{equation}\label{claim2}
\frac{1}{2}\frac{d}{dt}\int_\RR a w^2 d\x
\le C |\dot{X}(t)|^2 + C \int_\RR (w_\x(t,\x))^2 d\x,
\qquad \text{for a.e. }t \ge T.
\end{equation}
This can be shown as follows.
We first observe that the definition of the shift gives 
\[
2s w(t,\x) = \frac{2s}{M}\dot{X}(t)
+\int_\RR \big(w(t,y)-w(t,\x)\big) \util'(y)dy.
\]
By the fundamental theorem of calculus and the Cauchy--Schwarz inequality, we have
\[
\abs{w(t,y)-w(t,\x)} \le \sqrt{\abs{y-\x}\int_\RR (w_\x(t,\x))^2 d\x}.
\]
The exponential decay of \(\util'\) discussed in Section \ref{sec:prelim} implies that 
\[
\int_\RR \abs{y-\x}^\frac{1}{2} \abs{\util'(y)} dy
\le C\big(1+\abs{\x}\big)^\frac{1}{2},
\]
and thus we find that
\begin{equation}\label{upperw2}
\abs{w(t,\x)}^2
\le C \left(|\dot{X}|^2 + \big(1+\abs{\x}\big)\int_\RR (w_\x(t,\x))^2 d\x\right).
\end{equation}
This, together with the bound \(a(\x)\le 1+\x^2\) and the exponential tail of \(\util'\), implies
\[
|\dot{X}| \int_\RR a \abs{w} \abs{\util'} d\x
+\frac{1}{2} \int_\RR a w^2 \abs{\util'} d\x
\le C |\dot{X}|^2 + C\int_\RR (w_\x)^2 d\x.
\]
Moreover, it simply follows that 
\[
-\int_\RR a (w_\x)^2 d\x
-\frac{3}{2}\d \int_\RR a' (w_\x)^2 d\x
\le \frac{3}{2}\d \int_\RR \abs{a'} (w_\x)^2 d\x
\le C\int_\RR (w_\x)^2 d\x.
\]
It remains to estimate the following term:
\[
\int_\RR G(t,\x) (w(t,\x))^2 d\x
\coloneqq
\int_\RR \left(\frac{1}{2}\left(a'' + \d a''' + a'(\util-\dot{X}) \right)
+ \frac{1}{3}a' w \right) w^2 d\x
\]
By the far-field limits of \(\util\), the sign of \(a'\), and the derivative bounds above, we may choose \(L>0\) such that 
\[
a'\util \le -\frac{s}{2}\abs{a'}, \qquad
\abs{a''+\d a'''} \le \frac{s}{8}\abs{a'}, \qquad
\text{for } \abs{\x} \ge L.
\]
Thanks to the choice of \(T\), we also find that for \(t\ge T\), 
\[
\frac{1}{2}|\dot{X}| + \frac{1}{3} \abs{w} \le \frac{s}{16}.
\]
It then follows that for \(t\ge T\), 
\[
G(t,\x)
\le \left(-\frac{s}{4}+\frac{s}{16}+\frac{s}{16}\right) \abs{a'(\x)}
=-\frac{s}{8}\abs{a'(\x)}, \qquad
\text{for } \abs{\x} \ge L.
\]
On \([-L,L]\), the coefficient function \(G\) is bounded uniformly in \(t\ge T\).
Thus, \eqref{upperw2} implies that 
\[
\int_\RR G w^2 d\x
\le C\int_{-L}^L w^2 d\x
\le C|\dot{X}|^2 + C\int_\RR (w_\x)^2 d\x.
\]
Gathering all the estimates above, we obtain \eqref{claim2}.

\vspace{2mm}
We now recall from \eqref{contraction} that
\[
\frac{1}{2} \frac{d}{dt} \int_\RR w^2 d\x
+\frac{2s\big(M-\frac{1}{2}\big)}{M^2} |\dot{X}|^2
+\frac{1}{101}\int_\RR (w_\x)^2 d\x
\le 0.
\]
Since \(M>\frac{1}{2}\), integration in time yields 
\[
\int_T^\infty |\dot{X}(t)|^2 dt
+\int_T^\infty \int_\RR (w_\x(t,\x))^2 d\x dt
<\infty.
\]
Then, using \eqref{aw2T} and \eqref{claim2}, we find that 
\[
\sup_{t\ge T} \int_\RR a(\x)(w(t,\x))^2 d\x < \infty.
\]
Since the weight \(a\) is even and increasing in \(\abs{\x}\), for every \(R>0\) and \(t\ge T\) we have 
\[
\int_\RR (w(t,\x))^2 d\x
\le 2R \norm{w(t,\cdot)}_{L^\infty(\RR)}^2
+\frac{1}{a(R)} \sup_{\t\ge t} \int_\RR a(\x) (w(\t,\x))^2 d\x.
\]
The first term tends to zero as \(t\to\infty\) for each fixed \(R\).
Then, taking \(R\to\infty\), we conclude that 
\[
\lim_{t\to\infty}\norm{w(t,\cdot)}_{L^2(\RR)} = 0.
\]
This completes the proof of Theorem \ref{thm:main}. \qed

\subsection{Proof of Theorem \ref{thm:rate}}\label{sec:rate}
The proof of Theorem \ref{thm:rate} follows the argument in \cite[Theorem 1.2]{SS-JNW25}, where a certain spectral condition was assumed.
Indeed, this spectral assumption was first introduced in \cite{BBHY-JDE25} to obtain the \(L^2\)-contraction estimate \eqref{L2-stable} through a computer-assisted analysis.
This assumption enters the argument in \cite{SS-JNW25} only through the \(L^2\)-contraction estimate, that is, the spectral assumption was not used when obtaining the convergence rate from the contraction estimate.
As \eqref{L2-stable} was already obtained without the spectral assumption, under the first moment assumption \eqref{moment} the argument in the proof of \cite[Theorem 1.2]{SS-JNW25} therefore yields the \(L^p(\RR)\) stability and decay rates stated there.

\vspace{2mm}
A slight refinement of the argument gives the little-\(o\) decay estimates in \(L^p(\RR)\) for \(2\le p<\infty\).
We first recall from \cite[(3.5)]{SS-JNW25} that for any \(T>0\),
\[
\sup_{0<t<T} \int_\RR \abs{\x} (w(t,\x))^2 d\x
+\int_0^T \int_\RR (w(t,\x))^2 d\x dt
\le C,
\]
where \(C>0\) is a constant independent of \(T\).
Taking \(T\to\infty\), we find that
\[
\int_0^\infty \int_\RR (w(t,\x))^2 d\x dt \le C.
\]
Then, since \eqref{contraction} (or \eqref{L2-stable}) implies that \(t\mapsto\norm{w(t,\cdot)}_{L^2(\RR)}\) is non-increasing, we obtain
\[
\frac{t}{2} \int_\RR (w(t,\x))^2 d\x
\le \int_{\frac{t}{2}}^t \int_\RR (w(\t,\x))^2 d\x d\t
\le \int_{\frac{t}{2}}^\infty \int_\RR (w(\t,\x))^2 d\x d\t
\to 0 \qquad \text{as }t\to\infty.
\]
It then follows that 
\[
\norm{w(t,\cdot)}_{L^2(\RR)} = o(t^{-\frac{1}{2}})
\qquad \text{as }t\to\infty.
\]

Note by \eqref{timeasy} that \(\norm{w(t,\cdot)}_{L^\infty(\RR)}\) is uniformly bounded for large \(t\).
Thus, for every \(2<p<\infty\), interpolation shows that
\[
\norm{w(t,\cdot)}_{L^p(\RR)}
\le \norm{w(t,\cdot)}_{L^2(\RR)}^{\frac{2}{p}}
\norm{w(t,\cdot)}_{L^\infty(\RR)}^{1-\frac{2}{p}}
=o(t^{-\frac{1}{p}}) \qquad \text{as }t\to\infty.
\]
This completes the proof of Theorem \ref{thm:rate}. \qed

\vspace{2mm}
\noindent \textbf{Conflict of interest.} The authors declare no conflict of interest.

\vspace{2mm}
\noindent \textbf{Data availability statement.} The authors do not analyze or generate any datasets, as this work is purely theoretical and mathematical.

\vspace{2mm}
\noindent \textbf{Declaration of the use of AI.}
During the preparation of this manuscript, the authors used ChatGPT (OpenAI) for language editing and to help identify suitable numerical choices in the estimates, which enabled them to extend the parameter range from \((\frac{1}{4},\frac{7}{3})\) to \((\frac{1}{4},\frac{5}{2})\).
All essential mathematical ideas and arguments were developed independently by the authors.
All text was initially written by the authors, who carefully reviewed all AI-generated suggestions and take full responsibility for the content and accuracy of the manuscript.

\bibliographystyle{plain}
\bibliography{reference}

\end{document}